\documentclass[12pt]{amsart}

\title{Anti-Ramsey problems for matchings, partitions and linear equations }
\author{Ivan Janjić}
\address{}
\author {Nina Kam\v{c}ev}
\address{Department of Mathematics, Faculty of Science, University of Zagreb, Zagreb, Croatia}
\email{nina.kamcev@math.hr}
\author{Tadej Petar Tukara
}\address{Department of Mathematics, Faculty of Science, University of Zagreb, Zagreb, Croatia}
\email{tadej.tukara@math.hr}

\thanks{N.~Kam\v cev and T.P.~Tukara 
are supported by the Croatian Science Foundation, project number HRZZ-IP-2026-2389 (TEPiC), and by the European Union -- NextGenerationEU through the National Recovery and Resilience Plan 2021–2026 Institutional grants of the University of Zagreb, Faculty of Science (PMF-PRESTIGE)}

\makeatletter
\let\origsection=\section \def\section{\@ifstar{\origsection*}{\mysection}} 
\def\mysection{\@startsection{section}{1}\z@{.7\linespacing\@plus\linespacing}{.5\linespacing}{\normalfont\scshape\centering\S\hspace{1pt}}}
\usepackage{amsmath,amssymb,amsthm}
\usepackage{mathrsfs}
\usepackage{mathabx}\changenotsign
\usepackage{dsfont}
\usepackage{url}
\usepackage{colortbl}

\usepackage{xcolor}
\usepackage[backref]{hyperref}
\hypersetup{
	colorlinks,
	linkcolor={red!60!black},
	citecolor={green!60!black},
	urlcolor={blue!60!black}
}

\usepackage[open,openlevel=2,atend]{bookmark}

\usepackage{doi}

\usepackage{natbib}
\bibpunct[, ]{[}{]}{,}{n}{}{,}%

\usepackage{hyperref}
\usepackage[T1]{fontenc}
\usepackage{lmodern}
\usepackage[babel]{microtype}
\usepackage[english]{babel}
\usepackage{subfiles}

\usepackage{tikz}
\usetikzlibrary{calc,decorations.pathmorphing,decorations.pathreplacing}
\pgfdeclarelayer{background}
\pgfdeclarelayer{foreground}
\pgfdeclarelayer{front}
\pgfsetlayers{background,main,foreground,front}

\usepackage{geometry}
\numberwithin{equation}{section}
\numberwithin{figure}{section}

\usepackage{enumitem}

\theoremstyle{plain}
\newtheorem{thm}{Theorem}[section]

\newtheorem{prop}[thm]{Proposition}

\newtheorem{claim}[thm]{Claim}

\newtheorem{cor}[thm]{Corollary}
\newtheorem{lemma}[thm]{Lemma}

\theoremstyle{definition}

\newtheorem{definition}[thm]{Definition}

\newtheorem{question}{Question}[section]

\newtheorem{remark}[thm]{Remark}

\let\eps=\varepsilon
\let\theta=\vartheta
\let\rho=\varrho
\let\phi=\varphi

\def\NN{\mathds N}
\def\ZZ{\mathds Z}

\def \ZZm{\ZZ_m^{\times}}

\def\cF{{\mathcal F}}
\def\cH{{\mathcal H}}

\def\cR{{\mathcal R}}
\def\cS{{\mathcal S}}

\usepackage{enumitem}

\renewcommand\labelenumi{(\roman{enumi})}
\renewcommand\theenumi\labelenumi

\DeclareMathOperator{\ex}{ex}
\DeclareMathOperator{\ar}{ar}

\DeclareMathOperator{\im}{Im}

\let\polishlcross=\l
\def\l{\ifmmode\ell\else\polishlcross\fi}

\makeatletter
\def\moverlay{\mathpalette\mov@rlay}
\def\mov@rlay#1#2{\leavevmode\vtop{   \baselineskip\z@skip \lineskiplimit-\maxdimen
		\ialign{\hfil$\m@th#1##$\hfil\cr#2\crcr}}}
\newcommand{\charfusion}[3][\mathord]{
	#1{\ifx#1\mathop\vphantom{#2}\fi
		\mathpalette\mov@rlay{#2\cr#3}
	}
	\ifx#1\mathop\expandafter\displaylimits\fi}
\makeatother

\newcommand{\vrhup}[1]{\scaleobj{0.6}{\scalerel*{\rightharpoonup}{#1}}}
\newcommand{\nrhup}{\mathord{\scaleobj{0.6}{\scalerel*{\rightharpoonup}{x}}}}
\newcommand{\wrhup}{\scaleobj{0.6}{\scalerel*{\rightharpoonup}{W}}}
\def\vseq#1{\ThisStyle{  \mathord{\vbox{\offinterlineskip\ialign{    \hfil##\hfil\cr
					$\SavedStyle{}_{\smash{\vrhup#1}}$\cr
					\noalign{\kern-0.7\scriptspace}
					$\SavedStyle#1$\cr}}}}}
\def\seq#1{\ThisStyle{  \mathord{\vbox{\offinterlineskip\ialign{    \hfil##\hfil\cr
					$\SavedStyle{}_{\smash{\nrhup}}$\cr
					\noalign{\kern-0.5\scriptspace}
					$\SavedStyle#1$\cr}}}}}
\def\wseq#1{\ThisStyle{  \mathord{\vbox{\offinterlineskip\ialign{    \hfil##\hfil\cr
					$\SavedStyle{}_{\smash{\wrhup#1}}$\cr
					\noalign{\kern-0.7\scriptspace}
					$\SavedStyle#1$\cr}}}}}

\def \gh{{\ar^*}}
\def \cb{c}

\let\setminus=\smallsetminus
\let\emptyset=\varnothing

\let\to=\lra

\makeatletter
\newcommand{\pushright}[1]{\ifmeasuring@#1\else\omit\hfill$\displaystyle#1$\fi\ignorespaces}
\newcommand{\pushleft}[1]{\ifmeasuring@#1\else\omit$\displaystyle#1$\hfill\fi\ignorespaces}
\makeatother

\let\Jn=J

\begin{document}

    \begin{abstract}
    Consider an edge-coloured complete $k$-uniform hypergraph on $n$ vertices. How many colours are needed to force a rainbow perfect matching? This anti-Ramsey problem is closely related to the Erdős matching conjecture. We show that, for sufficiently large $n$, the problem reduces to an extremal question on just $k+1$ points. More specifically, it reduces to determining $\gh(k+1)$, where $\gh(k+1)$ is the minimal number of colours on the non-empty proper subsets of $[k+1]$ which force a rainbow partition.
    
Using the reduction to $\gh(k+1)$, we obtain new lower bounds that improve on the construction of Guo, Lu and Peng for $k>5$. We show that these bounds are asymptotically optimal in terms of $k$. We conjecture that determining $\gh$ is equivalent to a corresponding \textit{additive} anti-Ramsey problem which can be solved exactly.
    \end{abstract}

    \maketitle
    
	%************************* Introduction ****************************

\section{Introduction}

This paper concerns anti-Ramsey type problems. We are given a coloured set family (e.g.~complete graph or complete uniform hypergraph), and we aim to find a certain \textit{rainbow} subfamily -- a family whose edges all receive distinct colours. In general, anti-Ramsey problems ask for sufficient conditions on the colouring (for example, minimal number of colours, global constraints and degree constraints on the colouring). Edge-colourings of complete graphs with no rainbow triangle already appear implicitly in Gallai's work on transitively orientable graphs~\cite{Gallai1967}, while the general anti-Ramsey problem was introduced by
Erdős, Simonovits and Sós~\cite{ess75}. Since then, anti-Ramsey problems for graphs have been systematically investigated. For instance, the survey~\cite{fmo10} contains anti-Ramsey results on finding  cliques, paths, cycles, matchings and other graphs.

Rainbow embedding problems arise naturally in scheduling or resource-allocation problems, when edge-colourings encode conflicts and rainbow structures correspond to conflict-free configurations~\cite{cfmy11}. Our primary motivation, however, comes from the combinatorial phenomena and general methods that arise in studying these problems, including their connection with classical extremal problems and methods (see, e.g.~a survey due to Pokrovskiy~\cite{pokrovskiy22rainbow}). These connections include Tur\'an- and Dirac- type problems~\cite{fmr24,coulson20rainbow}, additive extremal problems~\cite{psz25rainbow} and extremal set theory~\cite{fk19,GLP23}. Embedding rainbow spanning structures is a particularly challenging class of problems -- in order to be able to cover the entire vertex set, advanced probabilistic methods have been developed or adapted~\cite{coulson20rainbow,dfr12,gj20rainbow,mps23rainbow}.

 Specifically, we are interested in the minimal number of colours \textit{forcing} a rainbow matching in a hypergraph. We focus on perfect matchings, but it is useful to lay out the more general background results, including the Erd\H os matching problem.

%\nk{can reorder if needed} Consider a set family $\mathcal F$ on a vertex set $V$. A \textit{matching} in $\mathcal{F}$ is [define matching, notation $M_s$, perfect matching, maybe even rainbow matching]. 

Let us introduce some notation. For a set family $\mathcal F$ on a ground set $V$ and a positive integer $c$, a \emph{$c$-colouring} $\mathcal F$ is a surjective function from $\mathcal{F}$ to a $c$-element set (e.g.~to $\{1, 2, \ldots, c$\}) -- we require surjectivity throughout the paper in order to have a genuine lower bound on the number of colours used. A \textit{matching}  $\mathcal{M} \subset \mathcal F$ is a subfamily consisting of disjoint subsets, and a \textit{perfect matching} or a \textit{partition} is a matching which covers all the elements of the ground set $V$.

If a family $\mathcal{F}$ consists only of $k$-element subsets of $V$, we refer to it as a \textit{$k$-uniform-hypergraph}, and its elements are called \textit{(hyper)edges}. $V$ is referred to as the \textit{vertex set}. In our asymptotic results, $k$ is fixed and $|V|$ is sufficiently large compared to $k$.  Let $M_s$ denote a $k$-uniform hypergraph matching consisting of $s$ edges. Let $\ex(n,k,M_s)$ denote the \textit{extremal function} of $M_s$, that is, the maximal number of edges in an $n$-vertex $k$-uniform hypergraph not containing a copy of $M_s$. Let $\ar(n,k, M_s)$ be the smallest number  $c$ such that every $c$-colouring of $K_n^{(k)}$ (the complete $n$-vertex $k$-uniform hypergraph) contains a rainbow copy of $M_s$. %Throughout the paper, a \emph{$c$-colouring} of a set family $\mathcal F$ on $V$ (e.g. will be a \textit{surjective} colouring of certain subsets of the groundset $V$ (or \textit{hyperedges}); surjectivity is used 

Elementary arguments imply that\footnote{
We would prefer to define $\ar()$ as the \textit{maximal} number of colours avoiding a rainbow matching, but the literature~\cite{GLP23,oy13} consistenly uses the current definition. This choice causes the additional `+1' term on both sides of the inequality.\\
The `+1` in Theorem~\ref{t:reduction} is also an artefact of how we chose to define $\gh$.
}
\begin{equation}
    \label{eq:1-elt-bound}
    \ex(n, k, M_{s-1})+2 \leq \ar (n,k,M_s)
    \leq \ex(n,k, M_s)+1.
\end{equation}
The upper bound is straightforward from the definitions. The lower bound is given by the following colouring: take an $n$-vertex hypergraph with $\ex(n, k, M_{s-1})$ edges not containing a copy of $M_{s-1}$, and colour its edges injectively; for all other edges, use a separate colour. This colouring does not contain a rainbow $M_s$-copy and uses $\ex(n, k, M_{s-1})+1$ colours, which implies~\eqref{eq:1-elt-bound}. In our setting, the lower bound tends to be closer to the truth, so we will investigate $\ar(n,k,M_s) -\ex(n, k, M_{s-1})$.

Determining $\ex(n,k, M_s)$ is a classical extremal problem dating back to Erd\H{o}s and Gallai~\cite{eg59,erdos65}. %\nk{does it make sense to study the PM-problem in a non-uniform setting?}
Erd\H os conjectured that, for $n \geq ks$,
\begin{equation}\label{eq:erdos-matching-conjecture}
	\ex(n,k,M_s) =\max
    \left\{ \binom{ks-1}{k}, \binom nk-\binom{n-s+1}{k}
	\right\},
\end{equation}
with two terms coming from two competing constructions~\cite{erdos65}. In our regime of interest, where $s$ is \textit{close to} $n/k$, the clique of size $ks-1$ gives a stronger lower bound. In fact, Frankl~\cite{frankl17} showed that $\ex(n,k,M_s) = \binom{ks-1}{k}$ for $s \geq (1-\eps)n/k$, and $\eps > 0$ sufficiently small. Related transitions also appear in non-uniform matching problems, such as the Erdős--Kleitman problem \cite{cw26}.

Anti-Ramsey results exhibit another transition: the behaviour of $\ar(n,k,M_s)-\ex(n,k,M_{s-1})$ changes abruptly at the point $s = n/k$ (i.e., for perfect matchings). For the remaining results, we assume that $k$ is fixed and $n$ is sufficiently large.

 Özkahya and Young \cite{oy13} conjectured that
\begin{equation}
    \label{eq:oy-nonperfect}
	\ar(n,k,M_s)- \ex(n,k,M_{s-1}) = 2
\end{equation}
whenever $n>ks$. For $n=ks$, they conjectured that the difference is $k+1$, assuming that $n$ is sufficiently large.  Frankl and Kupavskii  proved the Özkahya--Young conjecture in the range $n \geq 2ks - k-s +1$, far from the perfect-matching regime. Guo, Lu and Peng~\cite{GLP23} subsequently proved~\eqref{eq:oy-nonperfect} for $k = 3$ and large $n$, throughout
the remaining range $n>3s$. 

Our focus is on the case $n=ks$. Guo, Lu and Peng constructed a colouring disproving the Özkahya--Young conjecture for $n=ks$. They showed that
\begin{equation}
    \label{eq:3-glp-conj}
    \ar(n, k, M_s) - \ex(n, k, M_{s-1})  = \ar(n, k, M_s) - \binom{n-k-1}{k}
     \geq \binom{k}{\lceil \frac{k+1}{2} \rceil} +2.
\end{equation}
and asked whether their construction is optimal.

%Our focus in is on the case $n = ks$, $k \geq 4$. Note that then $\ex(n, k, M_{s-1}) = \binom{n-k-1}{k}$.

We strengthen the Guo-Lu-Peng lower bound for $k \geq 6$. An important step is reducing $\ar(n,k,M_s) - \ex(n,k,M_{s-1})$ to another interesting anti-Ramsey problem, which is bounded in terms of $k$. Namely, let $\gh(r)$ be the maximal number of colours $c$ for which there exists a $c$-colouring of the non-empty proper subsets of $[r] = \{1, \ldots, r\}$ avoiding a rainbow partition. Our first result is a reduction from $\ar(n, k, M_s)$ to  $\gh(k+1)$.  %It is interesting that $\ar(n, k, M_s)$ and $h(k+1)$ come from two ambient set systems.
\begin{thm}
    \label{t:reduction}
    Let $k$ and $s$ be integers, where $k \geq 3$ and $s$ is sufficiently large in terms of $k$. Then, for $n = ks$,
    $$
    \ar(n, k, M_s) - \binom {n-k-1}{k} = \gh(k+1)+1.
    $$
\end{thm}
This result for $k=3$, as well as the argument for $\gh(4)=4$, is implicit in~\cite{GLP23}. For $k \in \{4,5\}$, it is not difficult to confirm that~\eqref{eq:3-glp-conj} is sharp by computing $\gh(5)$ and $\gh(6)$ manually, but a new phenomenon emerges from $k=6$. We also briefly discuss at the end of Section~\ref{sec:reduction} how the argument of $\cite{GLP23}$ for $\frac nk > s> \frac nk (1-\eps)$ can be extended for $k\geq 4$.

%\nk{Perhaps: In the Appendix, we also extend the argument of~\cite{GLP23} and prove~\eqref{eq:oy-nonperfect} for $k \geq 4$ and $\frac nk > s> \frac nk (1-\eps)$ (for small positive $\epsilon$). This result (observation?) is discussed in more detail in Section~\ref{sec:upper-bounds}.}-for the future, if we decide to add an appendix

Problems related to $\gh(r)$ have also been studied, but we have not found anti-Ramsey problems equivalent to ours. Specifically, the analogous extremal problem is known as the Erd\H{o}s--Kleitman problem~\cite{kleitman68,fk18}. Frankl and Kupavskii~\cite{fk19} considered a coloured variant, but it has no direct implications on $\gh(r)$.

Secondly, we obtain asymptotic bounds on $\gh(r)$. The lower bound on $\gh(r)$ is surprisingly subtle, depending on the multiplicative structure of $\lceil r/2 \rceil$, but we suspect that it is optimal. The construction, presented in Section~\ref{sec:additive-construction}, uses intuition from extremal set theory and elementary number theory.
\begin{thm}
    \label{t:h-lower-bound}
    Let $r \geq 3$, and write
    \begin{equation}
        \label{eq:4-k-factorisation}
        \left \lceil \frac r2 \right \rceil  = 2^a 3^b p_1^{\alpha_1} \dots p_\ell^{\alpha_\ell},
    \end{equation}
    where $p_1, \ldots, p_\ell\geq 5$ are distinct primes and $a, b \geq 0$ and $\alpha_i \geq 1$ are integers.
    Then $$\gh(r) \geq  \binom{r-1}{ \lceil \frac r2 \rceil} +a + b
    +2(\alpha_1 + \dots + \alpha _\ell).$$
\end{thm}
    Combining Theorems~\ref{t:reduction} and~\ref{t:h-lower-bound} (with $r = k+1$) gives an improvement of $a +b +2(\alpha_1 + \dots \alpha_{\ell})-1$ over the lower bound~\eqref{eq:3-glp-conj}; this improvement is positive whenever $k+1 \geq 7$.

    We also prove an upper bound on $\gh(r)$ which is asymptotic to $\binom {r-1}{\lceil \frac r2 \rceil}$ for large $r$.
    \begin{thm}
        \label{t:h-upper}
        For $r \geq 3$,
            $\displaystyle \gh(r) \leq \binom{r-1}{  \left \lceil \frac r2 \right \rceil} + 2\binom {r}{  \left \lfloor \frac r3 \right \rfloor}$.
    \end{thm}
    The upper bound is proved using classical results from extremal set theory, and the proof gives insight into the structure of \textit{extremal} colourings (those achieving a maximal number of colours). Note that the error term is exponentially smaller than the main term, but we have not attempted to optimise it. 
    Consequently, we have the following asymptotic result on $\ar(n,k,M_s)$.

    \begin{cor}
        Let $k$ and $s$ be integers, where $k\geq 3$ and $s$ is sufficiently large in terms of $k$. Then, for $n=ks$,
        \[
            \ar(n,k,s) - \binom{n-k-1}{k} = (1+o(1)) \binom{k}{\lceil\frac {k+1}2\rceil}. 
        \]
    \end{cor}

    Theorems~\ref{t:reduction},~\ref{t:h-lower-bound},~\ref{t:h-upper} are proven in Sections~\ref{sec:reduction}, \ref{sec:lower-bound} and~\ref{sec:upper-bounds}  respectively.

    Finally, in Section~\ref{sec:cond-ub} we will prove a \textit{conditional} reduction of $\gh(r)$ to an arithmetic anti-Ramsey problem. Somewhat vaguely, we will show that if one only considers a natural class of colourings (which includes the conjectured extremal ones), then the lower bound from Theorem~\ref{t:h-lower-bound} is sharp.  In the Concluding remarks, we discuss why this reduction is indeed evidence towards the lower bound being sharp. It is even possible that stability versions of Theorem~\ref{t:h-upper} can be used to determine $\gh(r)$ and thus $\ar(n,k, M_s)$.

 %   We follow the conventions of \cite{GLP23}. We use the notation $[n]=\{1,\dots ,n\}$. We denote by $\binom Sk$ the family of all subsets of $S$ of size $k$.
  %  The anti-Ramsey number $ar(n,k,M_s)$ of an $s$-matching is the smallest integer $c$ such that each edge-coloring of the $n$-vertex $k$-uniform complete hypergraph with exactly $x$ colors contains an $s$-matching with distinct colors. 
   % For a hypergraph $\cH$, $\delta_1 (\cH)$ denotes the minimum $1$-degree of $\cH$.

    \section{Auxiliary claims}
Recall that $[n] = \{1, \ldots, n \}$. For a set $V$, $2^V$ denotes the \textit{power set} of $V$. For a hypergraph $\cH$, $\delta_1 (\cH)$ denotes the minimum vertex-degree of $\cH$.
    \begin{thm}[Daykin and Häggkvist \cite{DH1981}]
    \label{thm: DH-min-degree} Let $k\mid n$ and let $\cH$ be a $k$-uniform hypergraph on $n$ vertices such that 
    \[
        \delta_1(\cH)>\frac{k-1}{k}\left(\binom{n-1}{k-1}-1\right).
    \]
    Then $\cH$ contains a perfect matching.
    
    \end{thm}

    A \textit{Sperner family} is a set family in which none of the sets contains another (that is, an antichain in the inclusion poset). An \textit{intersecting family} is a family that does not contain a pair of disjoint subsets.
    \begin{thm}[Bollobás~\cite{BOLLOBAS1973363}] \label{thm: LYM-style-ineq} Let $\cF \subseteq 2^{[n]}$ be an intersecting Sperner family and assume that for all $F \in \cF$ we have $|F| \leq \frac n2$, then 
    \[
        \sum_{F \in \cF} \frac{1}{\binom{n - 1}{|F| - 1}} \leq 1.
    \]
    \end{thm}

	%****************************** Reduction to the optimization problem ****************************
    
    \section{Reduction to the \textit{finite} problem}\label{sec:reduction}
        In this Section, we will prove Theorem~\ref{t:reduction}. Our argument follows the outline of Guo--Lu--Peng. We first redefine the function $\gh$ from the introduction. %They focus on the case $k=3$, but they also try cover the full range of $k$ and $s$ (complementing~\cite{fk19}), which makes the argument less transparent.
        
       % An adaptation of the upper-bound argument also yields the proof of the \"Ozkahya--Young conjecture for $n$ \textit{close to} $ks$. 
     %   \begin{prop}
   %         If $ks(1+\eps)>n>ks$, \nk{quantifiers!}, then
   %         $$diff \leq 2.$$
   %     \end{prop}
  %      The corresponding lower bound was proved in~\cite{oy13}.
        
        Let $W$ be a set of size $r\geq 3$. Let $P(W)=2^W\setminus \{\emptyset, W\}$. Given a colouring $f: P(W) \to \NN$, we recall that a \textit{rainbow partition} in $f$ is a partition $S_1, S_2,\ldots S_t$ of $W$ (where $t \geq 2$) such that
        \begin{equation}
        |\{f(S_1),f(S_2),\dots f(S_t)\}|=t.\label{eq: rainbow partition}
        \end{equation}
        The colouring is \textit{rainbow-partition-free} if it does not admit a rainbow partition of $W$. 
        % \nk{I want to rewrite this section roughly as follows.\\
        % (1) lower bound argument\\
        % (2) Extremal ingredient. Roughly, let $w = n-(k(s-1)-1) < \eps n$. Let $G$ be a $k$-graph with at least $\binom{n-w}{k}$ edges, let $W$ be the $w$ vertices with smallest degrees. If $M'$ is a matching covering at least $k+1$ vertices of $W$, then $M'$ can be completed to an $s$-matching in $G$.\\
        % (3) Deduce upper bound for $n=ks$ from (2).
        % (4) Deduce the proposition from (2).}
        
        % \nk{We will remove this paragraph but  first we need to check places that refer to it.} We say that a colouring $f : P(W)\to \NN$ of $P(W)$ is "rainbow-partition-free" if, for any partition of $W$ into $t\geq 2$ disjoint sets $S_1, S_2, \dots, S_t$, it holds that
        % \begin{equation}
        % |\{f(S_1),f(S_2),\dots f(S_t)\}|\leq t-1.\label{eq: no rainbow partition}
        % \end{equation}
        % In other words, the colouring $f$ does not contain a rainbow partition of $W$.
        Define 
        \[
        \gh(r)=\max\{|\im (f)|: f \text{ is a rainbow-partition-free colouring of W}\}.
        \]

    % \begin{thm}\label{thm: AR-reduction}
    %     For sufficiently large $n=ks$, the following holds
    %     % \[
    %     %     ar(n, k, M_s)= \binom{n-k-1}{k} + g(k)+1.
    %     % \]
    % \end{thm}

    Before proceeding, we prove the following auxiliary claim.
    \begin{lemma}\label{l: PM-w-min-degree-and-dense-edges}
        Let $k\geq 3$ be an integer, and let $\eps, \beta >0$ be constants such that $\sqrt\eps k <\beta <1$. Let $n$ be a sufficiently large integer such that $k\mid n$ and $H$ be a $k$-graph on vertex set $[n]$. If $e(H)>(1-\eps)\binom{n}{k}$ and $d_H(v)>\beta n^{k-1}$ for every $v\in [n]$, then $H$ has a perfect matching.
    \end{lemma}
    \begin{proof}
        The assumption that $e(H)>(1-\eps)\binom{n}{k}$ gives that all but at most $\sqrt \eps n$ vertices have degree at least $(1-\sqrt{\eps}\binom{n-1}{k-1}$). Otherwise,
        \[
            \binom{n}{k}-e(H)>\frac 1k \left(\sqrt \eps n \cdot \sqrt \eps \binom{n-1}{k-1}\right)=\eps \binom nk,
        \]
        a contradiction.
        Let $R=\{v\in V(H) : d_H(v)< (1-\sqrt \eps) \binom{n-1}{k-1}\}$ and $r=|R|$. Denote the vertices in $R$ by $v_1, \dots, v_r$, where $r\leq \sqrt \eps n$. One can greedily find a matching $\{e_1,\dots, e_r\}$ in $H$ such that $e_i\cap R= \{v_i\}$ for all $1\leq i\leq r$. Suppose $\{e_1,\dots , e_t\}$ is a matching in $H$ with $t<r$ satisfying the condition above. Since $d_H(v)> \beta n^{k-1}>krn^{k-2}$ for $v\in V(H)$, there exists an edge $e_{t+1}\in E(H)$ such that $e_{t+1}\cap R =\{v_{t+1}\}$ and $e_{t+1}\cap (\cup_{i=1}^{t}e_i)=\emptyset$. Continuing the process, we may find the desired matching $M=\{e_1, \dots , e_r\}.$

        Let $H'=H-V(M)$ and $n'=|V(H')|$. For every vertex $x\in V(H')$, it satisfies $d_{H'}(x)>(1-\sqrt{\eps})\binom{n-1}{k-1}-|V(M)|n^{k-2}>(1-(1+k!)\sqrt \eps)\binom{n-1}{k-1}>\frac {k-1}{k}(\binom {n'-1}{k-1}-1)$ for sufficiently large $n$. By Theorem~\ref{thm: DH-min-degree}, $H'$ has a perfect matching $M'$, and $M\cup M'$ is a perfect matching of $H$.
    \end{proof}

    \begin{proof}[Proof of Theorem \ref{t:reduction}]
        Denote $c(n,k)=\binom{n-k-1}{k} + \gh(k+1)+1.$
        The lower bound comes from the following example. Let $n=ks$, where $s\geq 2$, and let $U=[n-k-1]$ and $W=[n]\setminus U$. By the definition of $\gh$, there exists a rainbow-partition-free colouring $f$ of $W$ such that $\im(f)= [\gh(k+1)]$. We define the colouring $g : \binom{[n]}{k} \to [c(n,k)-1]$ as follows. Let $g_1: \binom Uk \to \left[\binom{n-k-1}{k}\right]$ be an arbitrary bijection.
        \[
            g(S) = \begin{cases}
                f(S\cap W),  & \text{if } S \cap W \neq \emptyset,\\
                g_1(S)+\gh(k+1), & \text{otherwise.}
            \end{cases}
        \]
        The colouring $g$ does not contain a rainbow perfect matching, as any such matching must contain sets $S_1,\dots, S_t$, which cover $W$, but then $S_1\cap W, \dots ,S_t\cap W$ is a disjoint partition of $W$, hence \[|\{g(S_1),g(S_2),\dots g(S_t)\}|=|\{f(S_1\cap W),f(S_2\cap W),\dots f(S_t\cap W)\}|\leq t-1.\] Therefore, there are sets $S_i\neq S_j$ with $g(S_i)=g(S_j)$. 
        
        Next, we prove the upper bound. As before, let $n=ks$, and let $c_k=\frac{1}{4(k+1)!}$. Suppose $f : E(K_n^k)\to [c(n,k)]$ is a colouring of $K_n^{(k)}$ using $c(n,k)$ colours. We will show that $f$ must contain a rainbow perfect matching. The following proof closely follows the proof of Lemma 5.4. in $\cite{GLP23}$.
        
        Let $G=G(f)$ be a subgraph of $K_n^{(k)}$ with exactly $c(n,k)$ edges such that each colour appears on exactly one edge of $G$. Assume WLOG that $d_G(1)\geq d_G(2)\geq \dots \geq d_G(n)$. Again, let $U=[n-k-1]$ and $W=[n]\setminus U$.
        
        \begin{claim}
        For all $x\in U$ we have $d_G(x)\geq  c_k n^{k-1}.$      
        \end{claim}
        \begin{proof}
        Assume that for some $x\in U$, $d_G(x)<c_kn^{k-1}$. Counting non-edges in $G[U]$ that are adjacent to $x$, we have
        \begin{equation}\label{eq: non-edges in U}
            \binom{n-k-1}{k}-e(G[U])> \binom{n-k-2}{k-1}-c_k n^{k-1} >2(k+1)c_kn^{k-1}
        \end{equation}

        Since $d_G(x)<c_k n^{k-1} + n^{k-2}|W|<2c_k n^{k-1}$, we have $d_G(y)\leq d_G(x)\leq 2c_k n^{k-1}$ for all $y\in W$, which implies        
            \begin{equation}\label{eq: edges in U}
                e(G[U]) > c(n,k)-2|W|c_k n^{k-1} > \binom{n-k-1}{k}-2c_k(k+1)n^{k-1}.
            \end{equation}
        Combining (\ref{eq: non-edges in U}) and (\ref{eq: edges in U}), we get a contradiction, hence $d_G(x)\geq c_kn^{k-1}$ for all $x\in U$.
        \end{proof}
    
        \begin{claim}\label{c: rainbow-W-implies-whole}
            If the colouring $f$ contains a rainbow matching $M$ such that every edge of $M$ intersects $W$ and $|V(M)\cap W| = k+1$, then $f$ contains a rainbow perfect matching.
        \end{claim}
        \begin{proof}
        Since $M$ is a matching we have $|M|\leq k+1$, hence \[|V(M)\cap U|\leq k|M|-k-1< k^2.\]
            Then 
            \[|U\setminus V(M)|= ks-k-1-|V(M)\cap U|\geq k(s-|M|).\]
            Let $P=\{e\in E(G) : f(e)\in f(M)\}$ and $G'=G[U\setminus V(M)]-P$. We show that there exists a matching of size $s-|M|$ in $G'$. We have
            \begin{align*}
                e(G') &> e(G[U])-|V(M)\cap U|n^{k-1}-|M|\\
                &> \binom{n-k-1}{k}- k^2n^{k-1} -(k+1)\\
                & > (1-\beta)\binom{|V(G')|}{k},
            \end{align*}

            where $0<\beta\ll 1.$ Recall that $\delta_1(G[U])>c_kn^{k-1}$. Thus, for every $x\in V(G')$, we have
            \begin{align*}
                d_{G'}(x) &\geq d_{G[U]}(x)-|V(M)\cap U||U|^{k-2}-k-1\\
                &\geq c_kn^{k-1}-k^2n^{k-2}-k-1 > \frac 12 c_k|V(G')|^{k-1}.
            \end{align*}
        By Lemma~\ref{l: PM-w-min-degree-and-dense-edges} we get a perfect  matching $M'$ in $G'$, and so $M\cup M'$ is a perfect matching.
        \end{proof}
    \begin{claim}\label{c: W-edges-independent-of-complement}
        Let $S\subset W$ with $S\neq \emptyset, S\neq W$. If there exist two edges $e_1,e_2 \in E(H')$ such that $S=e_1\cap W=e_2\cap W$ and $f(e_1)\neq f(e_2)$, then there is a matching $M$ in $H'$ covering~$W$.
    \end{claim}
    \begin{proof}
        Let $e_1$ and $e_2$ be two edges that satisfy the condition and $S'=W\setminus S$. Take any $g\in E(H')$ such that $g\cap W=S'$ and $g\cap e_1=g\cap e_2=\emptyset$ (such an edge exists for all $n$ large enough). Since $f(e_1)\neq f(e_2)$, we find that either $\{e_1, g\}$ or $\{e_2,g\}$ is a rainbow matching covering $W$.
    \end{proof}

    If there exist two edges that satisfy the conditions in Claim~\ref{c: W-edges-independent-of-complement}, we are finished. Suppose that such edges do not exist. That means that there is a function $f': P(W) \to [c(n,k)]$ such that $f(e)=f'(e\cap W)$, for all edges $e$ which intersect $W$. Since there are at most $\binom{n-k-1}{k}$ other edges, it must be that $|Im(f')|\geq \gh(k+1)+1$, so $f'$ cannot be rainbow-partition-free. Thus we can partition $W$ into sets $S_1,\dots, S_t$ so that $|f'(S_1),\dots, f'(S_t)|=t$. Now we can easily find a matching $M=\{e_1,\dots,e_t\}$ such that $e_i\cap W=S_i$ for $i=1,\dots ,t$, and this matching is rainbow, so we are finished by Claim~\ref{c: rainbow-W-implies-whole}.

    \end{proof}
  %\nk{The proof above can probably still be simplified (avoid defining all of $U, W, R$, more linear structure where we first say there is a suitable matching covering $W$). I dislike the notation for $H$.}¸-done

  The argument above can be extended to prove the conjecture of \"Ozkahya and Young for $ks(1+\eps)>n>ks$ -- namely,
  $\ar(n,k, M_s)- \ex(n,k, M_{s-1}) = \binom{k}{\left \lfloor \frac{k+1}{2} \right \rfloor}$. The main engine of the proof is the following observation which says that a slight modification makes the rainbow-partition-free colouring problem trivial. 
  We do not include the proof here since it is an extension of the argument from~\cite{GLP23}, along with Lemma~\ref{l: PM-w-min-degree-and-dense-edges}. However, the intuition is rather simple: the extremal construction for $\ex(n,k, M_{s-1})$ is a clique of size $k(s-1)-1 < n-k+1$; for the anti-Ramsey problem, the optimal construction is an injective colouring of $K^{(k)}_{k(s-1)-1}$, and the following observation indicates that only one colour can be used on the remaining edges.
    \begin{prop}
        Let $V = [k+2]$, and let $\mathcal{S}$ be the family of non-empty subsets of $V$ of size at most $k$. Lef $f$ be a  colouring of $\mathcal{S}$ using at least 2 colours. Then $f$ admits disjoint sets $A, B \subset V$ of different colours with $|A\cup B| \geq k+1$.
    \end{prop}
    \begin{proof}
        Assume that $f$ does not satisfy the conclusion. Let $f(\{ 1\})=c$. Using induction on $\ell$, we show that sets of size $\ell$ are assigned colour $c$.

        For the basis, let $i \in V\setminus\{1\}$. Taking $A:= V \setminus \{1,i\}$, we have $ f(\{1\}) = f(A) = f(\{i\})$, since otherwise $(A, \{1\})$ or $(A, \{i\})$ contradict the assumption on $f$.

        Now assume that the hypothesis holds for some $\ell$. For a set $A$ of size $k+1-\ell$, we can choose $B \in \binom {V}{\ell}$ disjoint from $A$. By the assumption on $f$, $f(B) = f(A) = c$. We conclude that $f(A) = c$ for $A \in \binom{V}{k+1-\ell}$.

        Now, let $|A| = \ell +1$. Since
         $|V \setminus A| = k+1-\ell$, we have $f(A) = f(V \setminus A)=c$, which completes the induction step.

         Hence $f(A)= c$ for all $A$ of size at most $k$.
        % Let $\binom Vk = \{A \subset V: |A| = k \}$. \nk{perhaps define this notation earlier}.  We distinguish two cases. Suppose that there are sets $A, B \in \binom Vk$ with $f(A) \neq f(B)$. We claim that either $|A \cap B|= k-1$, or there are $A'$ and $B' \in \binom Vk$ of different colours with $|A' \cap B'| > |A \cap B|$. Indeed, in the latter case, choose a set $C \in \binom Vk$ containing $A \cap B$ as well as an element of $A \setminus B$ and of $B \setminus A$. Then $f(C) \neq f(A)$ or $f(C) \neq B$. Proceeding with this procedure, we reach a pair $(A', B')$ with $|A' \cap B'| = k-1$.

        % For this choice of $A'$ and $B'$, there is $v \in V$ outside $A' \cup B'$. We may assume that $f(\{v\}) \neq f(A')$, which implies that $A' \cup \{v\}$ satisfies the conclusion.

    \end{proof}

\section{Lower bounds on $\gh(r)$}
    \label{sec:lower-bound}    In this section, we prove Theorem~\ref{t:h-lower-bound} and relate the function $\gh$ to an arithmetic problem on \textit{rainbow-zero-sum-free} colourings. This problem can be solved exactly using the results of {Bevilacqua, King, Kritschgau, Tait, Tebon and Young}~\cite{Bevilacqua2020Rainbow}.  To motivate the construction for $\gh$, we first present the construction due to Guo, Lu and Peng, which implicitly shows that
    \begin{equation}
        \label{eq:glp-construction}
        \gh(r) \geq \binom{r-1}{\lceil r/2 \rceil} +1.
    \end{equation} 

    Denote $W = [r]$. Recall that to prove a lower bound on $\gh$, one has to construct a colouring of $P(W)$, the non-trivial subsets of $W$, with no rainbow partition. For even $r$, the construction is simpler: sets of size $r/2$ are coloured injectively, except that complementary sets must receive the same colour. All remaining sets receive the same colour. This implies a lower bound
    $\gh(r) \geq  \frac 12 \binom{r}{r/2} +1= \binom{r-1}{ r/2 } +1.$ The following colouring is a unified construction (even and odd $r$).
    \begin{definition}
        \label{def:glp-construcion}
        Denote $W':=W \setminus \{v\}$ for a selected vertex $v$, and $m: = \left \lceil \frac r2 \right \rceil$. We construct the colourings $\psi$ as follows. For each $T \in \binom{W'}{m}$, assign a \textit{private} colour $z_T$ to $T$ and its complement $W \setminus T$; for all other sets $S$, define $\psi(S) = y$. We write 
    $$\mathcal {S}_r = \bigcup_{T \in \binom{W'}{m}} \{T, W \setminus T \},
    $$
    and call the members of $\mathcal{S}_r$ \textit{special}. Note that when $r$ is even, $\mathcal{S}_r = \binom {W}{m}$.
    \end{definition}

    It is not difficult to check that the colouring $\psi$ contains no rainbow partition, and this follows from the fact that every partition of size at least three contains at most one special set. More specifically, each special set $T$ intersects all special sets but $W \setminus T$, and this property will be exploited for the upper bound. The colouring $\psi$ implicitly appears in~\cite{GLP23}, and implies~\eqref{eq:glp-construction}.

    To improve on this bound, we first
realised that when $r\geq 8$ is divisible by 4, one more colour can be added to $\psi$ -- let all non-special sets of even size receive a colour $y_0$, and all sets of odd size keep the colour $y$; this colouring still contains no rainbow partition. More generally, in addition to the colouring $\psi$, non-special sets can be coloured using colours depending on their size only, and this naturally leads to the following \textit{additive} anti-Ramsey problem (as will be clear from the proof).   
   \begin{definition} 
       Let $m\geq2$ be an integer.  A \textit{rainbow-zero-sum-free colouring} $\varphi$ of $\ZZm$ is a colouring $\varphi: \ZZm \to X$ (for some set $X$) which does not admit a rainbow sequence $x_1, \ldots, x_t \in \ZZ_m^{\times}$ satisfying $x_1 + \dots + x_t = 0$.
       
       We define $\cb(m)$ to be the maximal number of colours in a (surjective) rainbow-zero-sum-free colouring of $\ZZm$.
For convenience, set $\cb(1):=0$.
       
%        A \emph{zero-sum} in $\ZZ_m\setminus\{0\}$ is a sequence $x_1, \ldots, x_t \in \ZZ_m^{\times}:= \ZZ_m \setminus \{ 0\}$ such that $x_1 + \dots + x_t = 0$. Given a colouring $\varphi : \ZZm \to \NN$, a zero-sum is \textit{rainbow} if $\varphi(x_i)$ are distinct for $i \in [t]$. We say that $\varphi$ is \emph{rainbow-zero-sum-free} if it contains no rainbow zero-sum, and
% define $\cb(m)$ to be the maximal number of colours in a (surjective) rainbow-zero-sum-free colouring of $\ZZm$.
% For convenience, set $\cb(1):=0$.
   \end{definition}

    We will show that $\gh(r) \geq \binom{r-1}{\lceil r/2\rceil}+ \cb(\left \lceil r/2 \rceil \right)$ and describe a construction for $\cb(\cdot)$ which implies Theorem~\ref{t:h-lower-bound}. In Section~\ref{sec:cond-ub}, we will show a \textit{conditional} matching upper bound on $\gh(r)$, which indicates that $\gh(r) =\binom{r-1}{\lceil r/2\rceil}+ \cb(\left \lceil r/2 \right \rceil)$ may hold.
 \begin{thm}\label{thm: g(k) lower bound}
            $$\gh(r) \geq \binom{r-1}{\lceil r/2  \rceil} + \cb(\lceil r/2 \rceil).$$
         \end{thm}

Before proving the theorem, we need a technical lemma.
     \begin{lemma}\label{l: triples suffice}
            Let $f$ be a colouring of $P(W)$ for $W = [r]$. If $f$ contains a rainbow partition, then it contains a rainbow partition of size at most 3. %\nk{perhaps mention then there are $S_1, S_2$ with $S_1 \cup S_2$ in one of those colours, or $S_1 $ and $S_1^c$ in same col.}
        \end{lemma}
        \begin{proof}          
            Let $S_1, \dots, S_t$ be a rainbow (under $f$) partition of $W$ with $t$ minimal, and assume that $t>3$.

            For any $A \in P(W)$, we may conclude that $f(A) = f(W \setminus A)$ by considering the corresponding bipartition of $W$.

            Similarly, for any disjoint $A, B \in P(W)$, the partition $A, B, W \setminus (A \cup B)$ is not rainbow by minimality of $t$, so 
            \begin{equation}
                \label{eq:A-B-union}
                f(A \cup B) = f(W \setminus (A \cup B)) \text{ lies in } \{f(A), f(B)\}.
            \end{equation}
            
            By the minimality of $t$, the partition $S_1 \cup S_2, S_3, \dots, S_t$ is not rainbow. This is possible only when $f(S_1 \cup S_2)=f(S_i)$ for some $i \in \{3, \dots, t\}.$ But then, using~\eqref{eq:A-B-union}, we have $f(S_i) = f(S_1)$ or $f(S_i) = f(S_2)$, contradicting the choice of $S_1, \ldots, S_t$.

         %   $S_1 \cup S_2, W \setminus (S_1 \cup S_2)$ is another partition for which (\ref{eq: no rainbow partition}) is true, hence $f(S_1 \cup S_2) = f(W \setminus (S_1 \cup S_2)).$

       %     Combining everything, we get for some $i \in \{3, \dots, t\},$ $f(S_i)=f(S_1 \cup S_2) = f(W \setminus (S_1 \cup S_2)) \in \{f(S_1), f(S_2)\},$ a contradiction with $f(S_i)$'s all different.
        \end{proof}

        \begin{remark}
            \label{rmk:additive-triples-suffice}
            A similar argument shows that to verify that $\varphi: \ZZm \to \NN$ is a rainbow-zero-sum-free colouring, it suffices to check that pairs and triples summing to zero are not \textit{rainbow}.
        \end{remark}
        
       Now we present the lower bound for rainbow-partition-free colourings. Note that for even $r$, the construction can actually be presented in a much simpler form, without requiring the special vertex $v$.
        \begin{proof}[Proof of Theorem~\ref{thm: g(k) lower bound}]
            Let $W := [r],~m := \lceil r/2  \rceil$, and $\phi : \ZZm \longmapsto [c(m)]$ be a surjective rainbow-zero-sum-free colouring of $\ZZm$. 
            
            Let $W'$, $\mathcal{S}_r$ and $\psi$ be as in Definition \ref{def:glp-construcion}. Assume private colours are integers in the range $[c(m) + 1, \binom{r-1}{m} + c(m)]$.

            For $S \subseteq W'$ that is not in $\mathcal{S}_r$, redefine $\psi$ on $S$ and $W \setminus S$ to be $\phi(|S| \pmod{m})$. This is well-defined as the only integer in $[r - 1]$ that is divisible by $m$ is $m$ itself, and subsets of $W'$ of that size are \emph{all} in $\mathcal{S}_r$. We abuse the notation and write $\phi(|S|)$ when we mean $\phi(|S| \pmod{m})$.
            
            By construction, the colouring has no rainbow partition of size 2. For $t=3$, let $\{S_1, S_2, S_3\}$ be a partition of $W$ and assume $v \in S_1$. In other words, $S_2, S_3, S_2 \cup S_3 \subset W'$.

            \emph{Case 1. $S_1 \in \mathcal{S}_r$.} Then $S_2 \cup S_3 \in \mathcal{S}_r$ and $|S_2 \cup S_3| = m$. Therefore, $|S_2| + |S_3| \equiv 0 \pmod{m}$, so $S_2$ and $S_3$ have the same colour.

            \emph{Case 2. $S_2 \in \mathcal{S}_r$.} Then $|S_2 \cup S_3| = m + |S_3| \equiv |S_3| \pmod{m}$, so $S_1$ and $S_3$ have the same colour.
            
            \emph{Case 3. $S_1, S_2, S_3 \notin \mathcal{S}_r$}. In other words, all sets get their colour from $\phi$, therefore
            \begin{equation*}
            \begin{split}
                |S_2|+|S_3|=|S_2 \cup S_3| 
                &\implies -|S_2 \cup S_3|+|S_2|+|S_3| \equiv 0 \pmod{m} \\
                &\implies |\phi(-|S_2 \cup S_3|), \phi(|S_2|), \phi(|S_3|)| \leq 2 \\
                &\implies |\phi(|S_2 \cup S_3|), \phi(|S_2|), \phi(|S_3|)| \leq 2 \\
                &\implies |\{\psi(S_1), \psi(S_2), \psi(S_3)\}| \leq 2.
            \end{split}
            \end{equation*}

            In conclusion, the colouring as defined above satisfies the premises of Lemma \ref{l: triples suffice}, therefore, it is rainbow-partition-free with $\binom{r - 1}{m} + c(m)$ colours.
        \end{proof}

   % Before proving the theorem, it is worth understanding $\cb(\cdot)$. The exact value of this function follows from the work of~\cite{Bevilacqua2020Rainbow}. Still, we include the proof of the lower bound, because this makes the construction implying Theorem~\ref{t:h-lower-bound} explicit and self-contained.

    \subsection{Rainbow-zero-sum-free colourings}
        \label{sec:additive-construction}
        The value of $\cb(m)$ is determined by the results of~\cite{Bevilacqua2020Rainbow}. Still, we present the lower bound construction because the problem studied by Bevilacqua et al.~is slightly different, and because this makes the lower bound on $\gh$ (and hence $\ar$) intuitive and self-contained.
        \begin{prop}
            \label{prop:c(k)}
            Let
        $$m = 2^a3^bp_1^{\alpha_1} \cdots p_\ell^{\alpha_\ell},$$
        where $p_i\geq 5$ are distinct prime numbers, $a,b \geq 0$ and $\alpha_1, \ldots, \alpha_\ell >0$. Then
        \begin{equation}\label{eq: c(m) exact}
            \cb(m) = a + b + 2(\alpha_1 + \dots + \alpha_\ell).
        \end{equation}
        \end{prop}
        \begin{proof}
    \textit{Lower bound.} We construct the colouring inductively. The base ($m=1$) is trivial. Suppose that $m = pm'$, and let $\varphi'$ be a zero-sum-free colouring of $\ZZ_{m'} \setminus \{0\}$. We construct a colouring $\varphi_p$ of $\ZZm$ as follows. If $x \in \ZZ_m$ is divisible by $p$, then $\varphi_p(x):=\varphi'(x/p)$.
    If $x$ is not divisible by $p$, we have two cases depending on $p$. If $p \in \{2,3\}$, we set $\varphi_p(x):=\mathsf{g}$, yielding one new colour. If $p \geq 5$, we introduce two new colours, $\mathsf{r}$ and $\mathsf{b}$, and set
    $$\varphi_p(x):= \begin{cases}
        \mathsf{r}, & x \equiv \pm 1 \pmod {p}\\
        \mathsf{b}, & \text{otherwise} 
    \end{cases}$$
    (also noting that arithmetic modulo $p$ is well-defined in $\ZZ_m$). It is not difficult to verify that the colouring is indeed rainbow-zero-sum-free, and the argument can be found in~\cite[Lemma 13]{Bevilacqua2020Rainbow}.

 %   We remark that it is not difficult to understand the colouring in a closed form, but writing it requires more notation than we would wish to introduce.

        \textit{Upper bound.}     In \cite{Bevilacqua2020Rainbow}, the authors investigate the smallest number of colours needed to guarantee a rainbow solution to the equation $x_1+x_2=kx_3$ in $\ZZ_m$. The case $k=1$ is relevant to us. Let $\varphi$ be a rainbow-zero-sum-free colouring of $\ZZm$, and extend $\varphi$ to a colouring of $\ZZ_m$ by assigning $0$ a separate colour $\varphi(0)$. We claim that the extended colouring does not contain a rainbow solution to $x_1 + x_2 = x_3$. Indeed, for every $y$ (including 0), $\varphi(y) = \varphi(-y)$. Hence, a rainbow triple $(y_1, y_2, y_3)$ summing to 0 would also satisfy $y_1 + y_2 = (-y_3)$ and $|\varphi(y_1), \varphi(y_2), \varphi(-y_3)|=3$. Hence, by Theorems 1 and 2 in~\cite{Bevilacqua2020Rainbow}, the number of colours in $\varphi$ is at most $a+ b+2(\alpha_1 + \dots + \alpha_\ell)$.
              
        %       If $0$ gets its own colour, then the case $k=1$ is equivalent to ours. To see this, note that $0+x+(-x)=0$ is a valid triple and $0$ getting its own colour forces \ref{Z_m sym}. Now,
        % \begin{equation*}
        %     x+y=z \Leftrightarrow  x+y+(-z)=0 \overset{\ref{Z_m rbf}}{\implies} |\{\phi(x),\phi(y), \phi(-z)\}| \leq 2 \overset{\ref{Z_m sym}}{\Leftrightarrow} |\{\phi(x),\phi(y), \phi(z)\}| \leq 2.
        % \end{equation*}

        % Using (\cite{Bevilacqua2020Rainbow}; Remark 2) and (\cite{Bevilacqua2020Rainbow}; Lemma 13) one constructs a colouring of $\ZZ_m$ that puts $0$ in its own colour, and is therefore symmetric. This colouring restricted to $\ZZ_m \setminus \{0\}$ satisfies \ref{Z_m sym} and \ref{Z_m rbf} using one less colour. As this lower bound matches the upper bound in their case, which is more general than ours, it is optimal here as well.

        % Therefore, if 
        % $$m = 2^a3^bp_1^{\alpha_1} \dots p_\ell^{\alpha_\ell}, p_i \geq 5,$$

        % then, by \cite[Theorem 1]{Bevilacqua2020Rainbow}, \cite[Remark 1]{Bevilacqua2020Rainbow} and \cite[Theorem 2]{Bevilacqua2020Rainbow}, 
        % \begin{equation}\label{eq: c(m) exact}
        %     c(m) = a + b + 2(\alpha_1 + \dots + \alpha_\ell).
        % \end{equation}
        \end{proof}
        Theorem \ref{t:h-lower-bound} now follows immediately by an application of~\ref{thm: g(k) lower bound} and \ref{prop:c(k)}.
      \subsection{Conditional upper bound}
        \label{sec:cond-ub}
    Finally, we prove the above-mentioned conditional upper bound on $\gh(r)$. 

    \begin{prop}
      \label{prop:conditional-upb}
        Let $W = [r]$ for some $r \geq 8$, and let $W'$, $\cS_r$ and $\psi$ be the objects from Definition~\ref{def:glp-construcion}. Let $f$ be a rainbow-partition-free colouring of $P(W)$. If $f$ coincides with $\psi$ on $\mathcal{S}_r$, then the image of $f$ contains at most $\binom{r-1}{\lceil r/2 \rceil} + \cb(\lceil r/2 \rceil)$ colours.
    \end{prop}
    Before the proof, note the only value not covered by this proposition is $r=7$ (since we checked that $\gh(6)=11$). We believe that a similar argument is valid for $r=7$, with a more careful case distinction.
    \begin{proof}
        Let $m= \lceil r/2 \rceil$, and note that $m \geq 5$. We start with an auxiliary claim.
        \begin{claim}
            \label{c:layer-col}
            If $A, B \subset W'$ are sets with $|A|=|B|\leq m-1$, then $f(A)=f(B)$.
        \end{claim}
        \begin{proof}
            First assume that $A$ and $B$ differ in only 2 elements, i.e.~$|A \setminus B|=1$. Since
            $$|(A \cup B \cup \{v\})^c | = r - (|A|+2) \geq m-|A|+2,$$
            there are at least three different sets $C_1,C_2, C_3$ of size $m-|A|$ such that the sets $A\cup C_i$ and $B\cup C_i$ are special for $i=1,2,3$. Since the colours $f(A\cup C_i)$, $f(B\cup C_i)$ for $i=1,2,3$ are all different, by the pigeonhole principle there is a set $C_j$, $j\in \{1,2,3\}$, such that $f(A), f(B)\notin \{f(A\cup C_j), f(B\cup C_j)\}$. 
            
            Since $f(A)\neq f(A\cup C_j)$, we must have either $f(A)=f(C_j)$ or $f(A\cup C_j)=f(C_j)$,
            otherwise $A$, $C_j$, $(A\cup C_j)^c$ would form a rainbow triple. An analogous statement is true for $B$. Hence, among the colours $f(A), f(B), f(A\cup C_j), f(B\cup C_j)$, two of them must be equal. Since $f(A), f(B)\notin \{f(A\cup C_j, f(B\cup C_j)\}$ and $f(A\cup C_j)\neq f(B\cup C_j)$, that is only possible if $f(A)=f(B)$. 

            We have shown that if $B \subset W'$ can be obtained from $A \subset W'$ by exchanging one element, then $f(A)=f(B)$. But every set $B \subset W'$ can be obtained from $A$ by a sequence of at most $m-1$ such moves, which implies the claim.
            
        \end{proof}
            Let $M$ be the image of $f$ on $\mathcal{T}:=\{A \subset W': |A| \leq m-1 \}$. We claim that all non-special sets $B$ are assigned colours from $M\cup f(\cS_r)$. Indeed, if $B$  is a (non-special) set of size at most $\lfloor \frac r2\rfloor-1$ containing $v$, then $B \cup A$ is special for some $A \in \mathcal{T}$, so $f(B)\in \{f(A) , f(B\cup A)\}\subseteq M\cup f(\cS_r)$. If $|B|\geq \lfloor \frac r2 \rfloor+1$, then $f(B)= f(B^c)$ lies in $M$.

            We define $\varphi: [m-1]\to M$ by $\varphi(a) = f(A)$ for some $A \in \mathcal{T}$ of size $a$% and assuming the natural bijection between $\ZZm$ and $[m-1]$
            ; $\varphi$ is well-defined since all sets of size $a \leq m-1$ are coloured the same by Claim~\ref{c:layer-col}. Moreover, $\varphi$ naturally corresponds to a colouring of $\ZZm$. We claim that $\varphi$ is rainbow-zero-sum-free. By Remark~\ref{rmk:additive-triples-suffice}, it suffices to consider pairs and triples with zero sum (modulo $m$).

            Let us check pairs $(a, m-a)$ first. We can choose disjoint sets $A, B \subset W'$ of size $a$ and $m-a$ respectively. The set $A \cup B$ is special, so $\varphi(a) = \varphi (m-a)$, as required. Secondly, let $a, b, c \in [m-1]$ with $a+b+c =m$. Consider the partition $(A, B, C, (A \cup B \cup C)^c)$ for disjoint sets $A, B, C$ of corresponding sizes. Since $(A \cup B \cup C)^c$ is special, $|\{f(A), f(B), f(C)\}|< 3$, which implies the same conclusion for $\varphi$. Finally, if $a+b+c = 2m$, we may replace them by $m-a$, $m-b$ and $m-c$, whose sum is $m$, and reach the same conclusion.
    \end{proof}

\section{Upper bounds}
    \label{sec:upper-bounds}
        In a rainbow-partition-free colouring $f : P(W)\to \NN$, call a set $R$ a \textit{representative} of colour $i$ if $f(R)=i$ and $|R| \leq |S|$ for every $S$ with $f(S)=i$. %Throughout this section, let $f$ be a rainbow-partition-free colouring, and fix a choice of representative $R_i$ for each colour $i$. 

        Since $f$ is rainbow-partition-free, every $S \in P(W)$ satisfies $f(S)=f(W \setminus S)$, so all colour representatives have size at most $ \frac{r}2$ . We now prove two lemmas about the structure of  representative sets, which will imply an upper bound on the number of colours via Theorem~\ref{thm: LYM-style-ineq}.

        \begin{lemma}\label{l: nested reps}
            Let $f$ be a rainbow-partition-free colouring of $W$, and let $R_i, R_j$ be representatives of distinct colours $i \neq j$. If $R_i \subseteq R_j$, then $2|R_i| \leq |R_j|$.
        \end{lemma}
        \begin{proof}
            Let $D := R_j \setminus R_i$. Since $i \neq j$ and hence $R_i \neq R_j$, $D$ is non-empty.

            The partition $R_i, D, W \setminus R_j$ cannot be rainbow. Since $f(R_i) \neq f(R_j)=f(W \setminus R_j),$ this forces $f(D) \in \{i, j\}$.

            $f(D)=j$ would contradict the minimality of $R_j$ in $f^{-1}(j)$, so $f(D)=i.$ By the definition of a representative, $|R_i| \leq |D|.$ 
            
            Finally, $2|R_i| \leq |R_i| + |D| = |R_i \cup D| = |R_j|.$
        \end{proof}

        \begin{lemma}\label{l: large reps intersect}
            Let $f$ be a rainbow-partition-free colouring of $W$, and let $R_i,R_j$ be representatives of distinct colours $i \neq j$, with $|R_i|=:a \leq b:
            =|R_j|$. If $2a + b > r$, then $R_i \cap R_j \neq \emptyset$. In particular, this holds whenever $a, b > \frac{r}3$.
        \end{lemma}
        \begin{proof}
            Suppose $R_i \cap R_j = \emptyset$, and let $D := W \setminus (R_i \cup R_j)$.
            
            If $D = \emptyset$, then $R_j = W \setminus R_i$, which implies $f(R_i)=f(R_j)$, a contradiction.

            Otherwise $R_i, R_j, D$ is a partition of $W$. Since $f(R_i) \neq f(R_j)$,  $f(D)$ must be equal to $i$ or $j$, but 
            $$|D| = r-a-b<a \leq b,$$
            which means that $D$ is strictly smaller than both $R_i$ and $R_j$. This is in contradiction with $R_i$ or $R_j$ being a representative of colour $f(D)$.
        \end{proof}

        % \begin{lemma}\label{l: large reps family}
        %     Let $\cR := \{R_i : |R_i| > \frac{r}3\}$ be a family of representatives of different colours, each with size greater than $r/3$. Then $\cR$ has the following properties:
        %     \begin{enumerate}
        %         \item\label{l: large reps family: i} $\cR$ is intersecting;
        %         \item\label{l: large reps family: ii} $\cR$ is a Sperner family;
        %         \item\label{l: large reps family: iii} $|R| \leq \frac{r}2$ for all $R \in \cR.$
        %     \end{enumerate}
        % \end{lemma}
        % \begin{proof}
        %     Property \ref{l: large reps family: i} follows from Lemma \ref{l: large reps intersect}, while \ref{l: large reps family: iii} holds by the choice of representatives. To prove \ref{l: large reps family: ii}, suppose $R_i \subset R_j$. Lemma \ref{l: nested reps} gives $|R_j| \geq 2|R_i| > \frac{2r}3 > \frac{r}2$, which contradicts \ref{l: large reps family: iii}.
        % \end{proof}

       % \begin{thm}\label{thm: g(k) upper bound}
        %    \[
        %    \gh(r) \leq \binom{r - 1}{\lceil r/2 \rceil} + 2\binom{r}{\lfloor r/3 \rfloor}
       %     \]
        %\end{thm}
        \begin{proof}[Proof of Theorem~\ref{t:h-upper}]
            Let $W := [r]$, and let $f : P(W) \longmapsto \NN$ be a rainbow-partition-free colouring and $B_r := \binom{r - 1}{\lfloor r/2  \rfloor - 1}.$ Notice that, since $\lceil r/2 \rceil + \lfloor r/2 \rfloor = r$, $B_r$ also equals $\binom{r - 1}{\lceil r/2 \rceil}$.

            For each colour $i$, fix one representative $R_i$. Let $\mathcal{R}_0$ be the set of chosen colour representatives.

            We split $\cR_0$ into two groups. Let $\cR \subset \cR_0$ be the set of representatives larger than $r/3$. Then $\cR$ has the following properties:
            \begin{enumerate}
                \item\label{l: large reps family: i} $\cR$ is intersecting;
                \item\label{l: large reps family: ii} $\cR$ is a Sperner family;
                \item\label{l: large reps family: iii} $|R| \leq \frac{r}2$ for all $R \in \cR.$
            \end{enumerate}
            Indeed, property \ref{l: large reps family: i} follows from Lemma \ref{l: large reps intersect}, while \ref{l: large reps family: iii} holds by the choice of representatives. To prove \ref{l: large reps family: ii}, suppose $R_i \subset R_j$. Lemma \ref{l: nested reps} gives $|R_j| \geq 2|R_i| > \frac{2r}3 > \frac{r}2$, which contradicts \ref{l: large reps family: iii}.

            Hence, $\cR$ satisfies the conditions of Theorem \ref{thm: LYM-style-ineq}, so
            $$\sum_{R \in \cR} \frac1{\binom{r - 1}{|R|-1}} \leq 1.$$
            Noticing that $\binom{r - 1}{|R|-1} \leq B_r$ for all $R \in \mathcal{R}$, we have
            $$
            |\cR| = \sum_{R \in \cR} 1  \leq \sum_{R \in \cR} \frac{B_r}{\binom{r - 1}{|R|-1}} \leq B_r.
           $$

        For $\cR_0 \setminus \cR$, we use the trivial upper bound
            \[
            |\cR_0 \setminus \cR| \leq \sum_{1 \leq t \leq \frac{r}3} \binom{r}{t}.
            \]
            For $1 \leq t \leq \frac{r}3$,
            \[
            \frac{\binom{r}{t-1}}{\binom{r}{t}}=\frac{t}{r - t + 1} < \frac 12,
            \]
            hence the sum is dominated by a geometric series with ratio 1/2, and its sum is less than $2\binom{r}{\lfloor r/3 \rfloor}.$ It follows that
            $$|\cR_0 |\leq B_r + 2\binom{r}{\lfloor r/3 \rfloor},$$
            as required.
        \end{proof}   
    \begin{remark}
        Notice that the error term can be further reduced by splitting $\cR_0 \setminus \cR$ into groups depending on their size and applying the LYM inequality to each group.
    \end{remark}

    \section{Concluding remarks}
        In this paper, we have studied the anti-Ramsey function $\gh(r)$ -- the minimum number of colours on non-empty proper subsets of $[r]$ avoiding a rainbow partition of $[r]$. We have shown  that $\gh(k+1)$ determines $\ar(n, k, M_s)$ for $ n = ks$ sufficiently large. Moreover, we have $\gh(r) \geq \binom{r-1}{\lceil r/2  \rceil} + \cb(\lceil r/2 \rceil)$, where $\cb(m)$ is the solution to the natural anti-Ramsey problem in $\ZZm$, which, interestingly, is not monotone in $m$ and depends on the multiplicative structure of $m$.

        \begin{question}\label{q: question-gh} Is it true that for $r \geq 5$,
        \begin{equation}
            \label{eq:question-gh}
            \gh(r) \leq \binom{r-1}{\lceil r/2  \rceil} + \cb(\lceil r/2 \rceil)?
        \end{equation}
        \end{question}

        Proposition~\ref{prop:conditional-upb} shows that the bound holds when the colouring is assumed to be \textit{essentially injective} on the special sets $\mathcal{S}_r$ (see Definition~\ref{def:glp-construcion}). This result and its proof are a strong indication that the answer to Question~\ref{q: question-gh} may be positive.

        In Section~\ref{sec:upper-bounds}, we used Bollob\'as' inequality on intersecting Sperner systems to control the number of colours used on the `central' sets (those of size roughly between $r/3$ and $2r/3$).  Up to isomorphism, extremal constructions for Bolob\'as' inequality come from the family of special sets $\mathcal{S}_r$ (specifically, one set from each complementary pair). These extremal constructions are very \textit{stable} (any construction achieving a near optimum is structurally close to the extremal one); there are quantitative statements of this form. 

        This proof outline gives an intuitive argument for why a rainbow-partition-free colouring of $P([r])$ disproving~\eqref{eq:question-gh} is unlikely; this argument is still far from a proof. Let $m:=\lceil r/2 \rceil$. If the colouring is \textit{close} to $\psi$ (see Definition~\ref{def:glp-construcion}), then a strengthening of Proposition~\ref{prop:conditional-upb} could imply that at most $\cb(m)$ colours are used on the non-special sets. On the other hand, if the colouring is \textit{far} from $\psi$, then the number of colours used in the middle layer is so far from $\binom{r-1}{m}$ that it cannot be compensated for using other layers. The second case is the one that seems more difficult to formalise. 

 % \bibliographystyle{amsplain}
  %  \bibliography{main}

\bibliographystyle{amsplain}

\end{document}